\documentclass[a4paper]{amsart}
\usepackage[lite]{amsrefs}
\usepackage{url}
\usepackage{amssymb}
\usepackage[all]{xy}
\CompileMatrices

\newtheorem{theorem}{Theorem}[section]
\newtheorem{proposition}[theorem]{Proposition}
\newtheorem{lemma}[theorem]{Lemma}
\newtheorem{corollary}[theorem]{Corollary}

\theoremstyle{definition}
\newtheorem{definition}[theorem]{Definition}
\newtheorem{construction}[theorem]{Construction}

\newtheorem{remark}[theorem]{Remark}

\newcommand{\CC}{\mathbb{C}}

\newcommand{\GG}{\mathbb{G}}
\newcommand{\HH}{\mathbb{H}}

\newcommand{\LL}{\mathbb{L}}
\newcommand{\PP}{\mathbb{P}}
\newcommand{\QQ}{\mathbb{Q}}
\newcommand{\TT}{\mathbb{T}}
\newcommand{\XX}{\mathbb{X}}
\newcommand{\ZZ}{\mathbb{Z}}

\DeclareMathOperator{\Aut}{\mathrm{Aut}}
\DeclareMathOperator{\Cl}{\mathrm{Cl}}

\DeclareMathOperator{\divi}{\mathrm{div}}

\DeclareMathOperator{\Hom}{\mathrm{Hom}}

\DeclareMathOperator{\lin}{\mathrm{lin}}

\DeclareMathOperator{\Pic}{\mathrm{Pic}}
\DeclareMathOperator{\pr}{\mathrm{pr}}
\DeclareMathOperator{\PGL}{\mathrm{PGL}}
\DeclareMathOperator{\Proj}{\mathrm{Proj}}
\DeclareMathOperator{\PSO}{\mathrm{PSO}}

\DeclareMathOperator{\rk}{\mathrm{rk}}
\DeclareMathOperator{\Spec}{\mathrm{Spec}}
\DeclareMathOperator{\Sym}{\mathrm{Sym}}

\title[Rank bound for automorphism groups]{A rank bound for the automorphism group of \\ smooth complete varieties of Picard number one}

\author[Marco Ghirlanda, J\"urgen Hausen]{Marco Ghirlanda, J\"urgen Hausen}

\address{Mathematisches Institut, Universit\"at T\"ubingen,
Auf der Morgenstelle 10, 72076 T\"ubingen, Germany}
\email{marco.ghirlanda@uni-tuebingen.de}

\address{Mathematisches Institut, Universit\"at T\"ubingen,
Auf der Morgenstelle 10, 72076 T\"ubingen, Germany}
\email{juergen.hausen@uni-tuebingen.de}

\subjclass[2020]{14L30}

\begin{document}

\begin{abstract}
We show that for any smooth complete complex variety of Picard
number one not isomorphic to a projective space,
the rank of its automorphism group is at most half of its
dimension plus one.
This bound is sharp and we determine all varieties attaining it. 
\end{abstract}

\maketitle


\section{Introduction}

Consider a smooth complete complex variety $X$ and its
group $\Aut(X)$ of algebraic automorphisms.
A classical result of Matsumura and Oort says that the identity
component $\Aut^0(X)$ is an algebraic group~\cite[Thm.~3.7]{MaOo}.
By Chevalley's structure theorem there is a unique largest
connected affine algebraic subgroup~$G_{a}$ of
$\Aut^0(X)$; see~\cite[Thm.~4.3.2]{Br}.
By the \emph{rank} of $\Aut(X)$ we mean the dimension of a
maximal torus of $G_{a}$.
For instance, the automorphism group $\PGL(n+1)$ of the projective
space $\PP^n$ is of rank~$n$.
The first main result of this article provides an upper bound
in terms of the dimension for the remaining smooth complete varieties
of Picard number one:

\begin{theorem}
\label{mainthm}
Let $X$ be a smooth complete complex variety of
Picard number one, not isomorphic to
a projective space.
Then the rank of the automorphism group
of~$X$ is bounded from above by
\[
\rk(\Aut(X))
\ \le \
\frac{\dim(X)}{2} + 1.
\]
\end{theorem}

The rank bound of Theorem~\ref{mainthm} is sharp,
and in our second main result we determine all
boundary cases:

\begin{theorem}
\label{mainthm2}
In the setting of Theorem~\ref{mainthm}, equality holds in the rank
bound if and only if $X$ is isomorphic to a $2s$-dimensional smooth
projective quadric $Q^{2s}$ or a Grassmannian $G(2,s+2)$ for some
$s \ge 2$.
\end{theorem}

Our proofs use $\ZZ^k$-graded affine algebras and their
face algebras, that means, the Veronese subalgebras arising
from the faces of the (polyhedral) weight cone.
The necessary background is developed in Section~\ref{sec:facealg}.
A milestone towards Theorem~\ref{mainthm} is the dimension
bound for torus actions on certain affine varieties given in
Theorem~\ref{thm:main-alg}.
The final proof of Theorem~\ref{mainthm} uses Cox rings:
The torus action lifts to the total coordinate space and
we can verify the assumptions for Theorem~\ref{thm:main-alg}.
The proof of Theorem~\ref{mainthm2} relies on a detailed
study of the projective varieties arising from face algebras
in the boundary case.


\section{Face algebras of graded affine algebras}
\label{sec:facealg}

By an \emph{$M$-graded affine algebra} we mean a finitely
generated integral $\CC$-algebra~$A$ graded by a lattice,
that means an abelian group $M$ isomorphic to some $\ZZ^n$.
A \emph{torus} is an algebraic group~$\TT$ isomorphic to
some $(\CC^*)^n$ and an \emph{(affine) $\TT$-variety}
is an irreducible (affine) variety $X$ endowed with a
morphical action $\TT \times X \to X$ of a torus $\TT$.

We will freely use the contravariant functorial equivalence
of the world of $M$-graded affine algebras with that of
affine $\TT$-varieties.
Let us briefly recall the central features of this 
correspondence. Given an $M$-graded algebra $A$,
we have
\[
\CC[M] \ := \ \bigoplus_{u \in M} \CC \chi^u,
\qquad\qquad
A \ = \ \bigoplus_{u \in M} A_u.
\]
The torus $\TT$ associated with $M$ is the spectrum of the
group algebra $\CC[M]$ and the~$\chi^u$ are precisely the
character functions on $\TT$.
The action of $\TT$ on $X = \Spec \, A$ is characterized
by the behaviour of its $\TT$-homogeneous functions
$f_u \in A_u$: 
\[
f_u(t \cdot x) \ = \ \chi^u(t)f_u(x)
\quad
\text{for all } t \in \TT, \ x \in X.
\]

\begin{definition}
Let $A$ be an $M$-graded affine algebra. The \emph{weight monoid}
is the additive submonoid $S(A) \subseteq M$ containing all
$u \in M$ with $A_u \ne \{0\}$.
The \emph{weight cone of} $A$ is the convex, polyhedral cone
$\omega(A) \subseteq M_\QQ = \QQ \otimes_\ZZ M$ generated by
the weight monoid $S(A) \subseteq M$.
\end{definition}

Observe that finite generation of the $M$-graded algebra $A$
implies finite generation of its weight monoid $S(A)$ and
thus, the weight cone $\omega(A)$ is indeed polyhedral.

\begin{remark}
\label{rem:pointprops}
For an $M$-graded affine algebra $A$ and its 
associated affine $\TT$-variety~$X$, the following
statements are equivalent:
\begin{enumerate}
\item
$A_0 = \CC$ and $A^* = \CC^*$.
\item  
$A_0 = \CC$ and $\omega(A)$ is pointed.
\item
$X$ has a $\TT$-fixed point $x_0$ lying in
the closure of each $\TT$-orbit.   
\end{enumerate}
If~(iii) holds, then $x_0 \in X$ is the only
$\TT$-fixed point of $X$ and it is called the
\emph{apex} of $X$.
Observe that, given~(iii), we have 
\[
X \text{ is smooth } \ \iff \ x_0 \in X \text{ is smooth}.
\]
\end{remark}

\begin{definition}
We call an $M$-graded affine algebra $A$ and, as well,
its associated affine $\TT$-variety $X = \Spec \, A$
\emph{pointed} if one of~\ref{rem:pointprops} (i), (ii) or (iii)
holds.
\end{definition}

\begin{proposition}
\label{prop:smoothchar}
Let $X$ be a pointed affine $\TT$-variety of
positive dimension.
Then the following statements are equivalent.
\begin{enumerate}
\item
$X$ is smooth apart from its apex and $X$ admits
a $\TT$-equivariant splitting $X \cong Y \times \CC$.
\item
$X$ is smooth.
\item
There is an isomorphism of $\TT$-varieties $X \cong \CC^n$,
where the torus $\TT$ acts diagonally on $\CC^n$.
\end{enumerate}
\end{proposition}

\begin{proof}
The implication ``(iii)$\Rightarrow$(i)'' is obvious.
Assume that~(i) holds. Then the apex $x_0 \in X$ is
the only possible singularity of $X$.
This forces $Y$ and hence $X$ to be smooth,
which gives (ii).

We show ``(ii)$\Rightarrow$(iii)''.
The $M$-graded algebra $A = \mathcal{O}(X)$ 
allows a presentation in terms of
homogeneous generators and relations
\[
A \ \cong \ \CC[T_1,\ldots,T_r]/\langle g_1, \ldots, g_s \rangle,
\]
where we may assume that the length $r$ of the
generator system is minimal.
Then, due to $A_0 = \CC$, no generator $T_i$ is of
degree zero.
Moreover, we claim that there is no relation of
the form
\[
g_j \ = \ T_k + h,
\quad
h \in \CC[T_1,\ldots,T_r],
\]
such that all monomials of $h$ differ from $T_k$.
Indeed, as the weight cone $\omega(A)$ is pointed
and no generator is of degree zero, $T_k$ can't
show up in a monomial of~$h$. Thus, $T_k=-h$
in $A$, contradicting to minimality of $r$.

Consequently, all the monomials of the $g_j$ are
either products of more than one variable or
powers of order at least two of a single variable.
Thus, for each $g_j$, its gradient vanishes
at $0 \in \CC^r$.
Look at the $\TT$-equivariant embedding
$X \subseteq \CC^r$ given by the homogeneous
generators $T_1, \ldots, T_r$.
Then $\TT$ acts diagonally on $\CC^r$ via
\[
t \cdot z = (\chi^{u_1}(t)z_1,\ldots,\chi^{u_r}(t)z_r),
\]
where $u_i \in M$ is the degree of $T_i$. Moreover,
$X \subseteq \CC^r$ has $\langle g_1, \ldots, g_s \rangle$ 
as its vanishing ideal and the $\TT$-action on $X$ equals
the one induced from $\CC^r$.
In particular, the apex is $x_0 = 0 \in \CC^r$.
We conclude $s=0$, as otherwise $x_0 \in X$ would be singular.
That means $X = \CC^r= \CC^n$.
\end{proof}

\begin{construction}
\label{constr:facealg}
Let $A$ be an $M$-graded affine algebra.  
Any face $\tau \preccurlyeq \omega(A)$
of the weight cone defines a sublattice
and a subalgebra:
\[
M_\tau \ := \ \lin_\ZZ(S(A) \cap \tau) \ \subseteq \ M,
\qquad
A_\tau \ = \ \bigoplus_{u \in M_\tau} A_u
\ \subseteq \ 
\bigoplus_{u \in M} A_u \ = \ A,
\]
the \emph{face lattice} and the \emph{face algebra}.
The inclusions $M_\tau \subseteq M$ and $A_\tau \subseteq A$
give rise to morphisms of the associated tori and affine varieties:
\[
\varphi \colon \TT \to \TT_\tau,
\qquad  
\pi \colon X \to X_\tau.
\]
Here $\varphi$ is an epimorphism and $\pi$ is a good quotient
for the action of the diagonalizable group
$G_\tau := \ker(\varphi)$ on $X$, as we have
\[
X_\tau
\ = \
\Spec \, A_\tau
\ = \
\Spec \, \mathcal{O}(X)^{G_\tau}. 
\]
We call $\TT_\tau = \Spec \, \CC[M_\tau]$ the \emph{face torus}
and $X_\tau = \Spec \, A_\tau$ the \emph{face variety} defined by
$\tau \preccurlyeq \omega(A)$.
Note that $X_\tau$ comes with an effective action of $\TT_\tau$.
\end{construction}

\begin{construction}
\label{constr:coarsen2Z}
Consider an $M$-graded affine algebra $A$, a face
$\tau \preccurlyeq \omega := \omega(A)$ and a
linear form $v \in \Hom(M,\ZZ)$ with
\[
v \vert_\omega \ge 0,
\qquad\qquad
v^\perp \cap \omega = \tau.
\]
Then $v \colon M \to \ZZ$ coarsens the $M$-grading
to $\ZZ$-grading such that the $\ZZ$-degree of any
$M$-homogeneous $f_u \in A_u$ satisfies
\[
\deg_\ZZ(f_u)
\ = \
\begin{cases}
0, &  u \in \tau,
\\
v(u) > 0, & u \in \omega \setminus \tau.
\end{cases}
\]
\end{construction}

\begin{lemma}
\label{lem:facediv}
Let $A$ be an $M$-graded affine algebra and
$\tau \preccurlyeq \omega(A)$.
If two non-zero $f,g \in A$ satisfy $fg \in A_\tau$,
then $f,g \in A_\tau$.
\end{lemma}

\begin{proof}
Coarsen the $M$-grading to a non-negative $\ZZ$-grading
as in Construction~\ref{constr:coarsen2Z}.
Then $fg \in A_\tau$ implies that $fg$ is of $\ZZ$-degree
zero.
This forces $f$ and $g$ to be $\ZZ$-homogeneous of degree
zero, which in turn implies $f,g \in A_\tau$.
\end{proof}

\begin{construction}
\label{constr:face2ideal}
Consider an $M$-graded affine algebra $A$,
its weight monoid $S = S(A)$ and  a face
$\tau \preccurlyeq \omega(A)$.
Then we obtain an ideal
\[
I_\tau
\ := \
\bigoplus_{u \in S \setminus \tau} A_u
\ \subseteq \
A.
\]
The face algebra $A_\tau \subseteq A$ projects
isomorphically onto the factor algebra $A/I_\tau$.
In particular, $I_\tau$ is prime and we obtain
a commutative diagram
\[
\xymatrix{
X_\tau
\ar@{}[r]|{\cong}
\ar@/_1pc/[rrr]_{\cong}
&
V(I_\tau) 
\ar@{}[r]|{\subseteq}
&
X
\ar[r]^{\pi \ }
&
X_\tau.
}
\]
Moreover, the homomorphism $\CC^* \to \TT$ defined by
$v \colon M \to \ZZ$ from Construction~\ref{constr:coarsen2Z}
induces a $\CC^*$-action on $X$ with fixed point set
given by
\[
X^{\CC^*} \ = \ V(I_\tau) \ \cong  \ X_\tau.
\]
The algebra of $\CC^*$-invariant functions is
$\mathcal{O}^{\CC^*}(X) = A_\tau$ and, consequently,
the morphism $\pi \colon X \to X_\tau$ is as well a good
quotient for the $\CC^*$-action on $X$.
\end{construction}

\begin{proof}
In order to see that $I_\tau \subseteq A$ is an ideal
it suffices to show that for any two homogeneous $f_u \in A$
and $g_w \in I_\tau$ the product $f_ug_w$ lies in $I_\tau$.
Otherwise, $f_ug_w \not\in I_\tau$. Then
$f_ug_w \in A_\tau$ and Lemma~\ref{lem:facediv} yields
$f_u,g_w \in A_\tau$. A contradiction to $w \not\in \tau$.
The remaining statements are obvious.
\end{proof}

\begin{remark}
\label{rem:intersectfacevar}
Let $A$ be an $M$-graded affine algebra 
and $\tau,\sigma \preccurlyeq \omega(A)$ two
faces of the weight cone.
\begin{enumerate}
\item
If $\tau \subseteq \sigma$, then $I_\tau \supseteq I_\sigma$
and $X_\tau \subseteq X_\sigma$.
\item
$I_{\tau \cap \sigma} = I_\tau + I_\sigma$ and
$X_{\tau \cap \sigma} = X_\tau \cap X_\sigma$.
\end{enumerate}
\end{remark}

\begin{proposition}
\label{prop:facalgfact}
Consider an $M$-graded affine algebra $A$,
a face $\tau \preccurlyeq \omega(A)$
and the associated $M_\tau$-graded face algebra
$A_\tau \subseteq A$. 
\begin{enumerate}
\item
If $A$ is pointed, then $A_\tau$ is pointed.
\item  
If $A$ is pointed and factorial, then $A_\tau$ is factorial.
\end{enumerate}
\end{proposition}

\begin{proof}
For~(i), observe that $A_\tau$ has weight cone $\tau$,
which inherits pointedness from $\omega(A)$.
Thus the assertion follows from Remark~\ref{rem:pointprops}.
In order to show~(ii), let $f \in A_\tau$ be
a non-zero non-unit. As $A$ is pointed, $f$ is a non-zero
non-unit in $A$ and we can write it as $f = f_1 \cdots f_r$
with primes $f_i \in A$.
Lemma~\ref{lem:facediv} shows $f_1, \ldots, f_r \in A_\tau$.
Obviously, each $f_i$ is prime in $A_\tau$.
\end{proof}

\begin{remark}
Given a face algebra
$A_\tau \subseteq A$ in a pointed $M$-graded algebra,
the apex $x_0 \in X$ maps to the apex of $X_\tau$
under $\pi \colon X \to X_\tau$ and, under the
identification $X_\tau \cong V(I_\tau) \subseteq X$
of Construction~\ref{constr:face2ideal}, the apex
$x_0 \in X$ even is the apex of $X_\tau$.
\end{remark}

\begin{proposition}
\label{prop:facealgpointedsmooth}
Let $A$ be a pointed $M$-graded affine algebra and 
$\tau \preccurlyeq \omega(A)$.
Assume that $X = \Spec \, A$ is smooth apart from
the apex $x_0 \in X$ and take a $\CC^*$-action on
$X$ as provided by Construction~\ref{constr:face2ideal}.
Then $X_\tau$ is smooth apart from the apex
and for every affine open subset $V$ of 
$X_\tau \setminus \{x_0\}$, setting $U := \pi^{-1}(V)$,
we obtain a $\CC^*$-equivariant isomorphism onto the
normal bundle
\[
\xymatrix{
U
\ar[rr]^{\cong}
\ar[dr]_\pi
&&
N_{V/U}
\ar[dl]^{\pr_V}
\\  
& V & 
}
\]
\end{proposition}

\begin{proof}
The assertion is directly obtained by applying~\cite[Thm.~2.5]{KaRu}
to the $\CC^*$-action on each $U = \pi^{-1}(V)$.
\end{proof}

\begin{proposition}
\label{prop:fact2codim2}
Let $A$ be a factorial $M$-graded affine algebra and 
$\tau \preccurlyeq \omega(A)$ a proper face.
Then $\dim(X_\tau) \le \dim(X)-2$ or there is
a $\TT$-equivariant splitting
$X \cong X_\tau \times \CC$.
\end{proposition}

\begin{proof}
Suppose $\dim(X_\tau)=\dim(X)-1$. 
Take a $\CC^*$-action on $X$ as provided by
Construction~\ref{constr:face2ideal} and
regard $X_\tau \subseteq X$ as the $\CC^*$-fixed
point set.
As $A$ is factorial, there is an homogeneous
prime element $f_u \in A_u$ with $\divi(f_u) = X_\tau$.
Moreover, any other homogeneous $g_w \in A_w$
of positive $\ZZ$-degree vanishes along the
$\CC^*$-fixed point set and thus is divisible by
$f_u$.
We conclude $A = A_\tau[f_u]$ and directly see
that the epimorphism $A_\tau[T] \to A_\tau[f_u]$
sending $T$ to $f_u$ is an isomorphism
and becomes $M$-graded by assigning to $T$ the
degree $u \in M$.
\end{proof}

\begin{corollary}
\label{cor:facealgsmall}
Consider a pointed, factorial, $M$-graded affine algebra $A$,
a proper face $\tau \preccurlyeq \omega(A)$ and
the face algebra $A_\tau \subseteq A$.
If the $\TT$-variety $X$ has the apex as a singular point
and is smooth elsewhere, then $\dim(X_\tau) \le \dim(X)-2$.
\end{corollary}

\begin{proof}
According to Proposition~\ref{prop:fact2codim2}, it suffices
to exclude the existence of a $\TT$-equivariant splitting
$X \cong X_\tau \times \CC$.
If we had such a splitting, Proposition~\ref{prop:smoothchar}
would give smoothness of $X$, which contradicts to
the singular apex of $X$.
\end{proof}

\begin{proposition}
\label{prop:facealgsmall}
Consider a pointed, factorial, $M$-graded affine algebra $A$,
a face $\tau \preccurlyeq \omega(A)$,  the face algebra
$A_\tau \subseteq A$ and $\pi \colon X \to X_\tau$.
If $\dim(X_\tau) > 1$, then the fiber $\pi^{-1}(x_\tau)$ over
the apex $x_\tau \in X_\tau$ is of codimension at least two
in $X$.
\end{proposition}

\begin{proof}
Suppose that the fiber $\pi^{-1}(x_\tau)$ contains a prime divisor $D$.
Factoriality yields $D = \divi(f)$ with a homogeneous prime
$f \in A$.
Consider any $h \in A_\tau \subseteq A$ of non-zero degree.
Then $h(x_\tau) = 0$.
Thus, $h = \pi^*(h) \in A$ vanishes along $\pi^{-1}(x_\tau)$,
hence $h = fg$ with some $g \in A$.
Lemma~\ref{lem:facediv} yields $f \in A_\tau$.
We conclude that $f \in A_\tau$ generates the vanishing
ideal of $x_\tau \in X_\tau$.
This implies $\dim(X_\tau) = 1$.
\end{proof}

Finally, we discuss the projective version of face varieties.
For a torus $\bar \TT$ and a pointed affine $\bar \TT$-variety
$\bar X$, we denote by $\hat X$ the open $\bar \TT$-invariant
subset obtained by removing the apex $\bar x_0 \in \bar X$.
We refer to the algebraic data corresponding to
the $\bar \TT$-variety $\bar X$ as the associated $M$-graded
algebra~$A$ and write $\omega := \omega(A)$ for the
weight cone.

\begin{construction}
\label{constr:Xtau2}
Let $\bar X$ be a pointed factorial effective affine
$\bar \TT$-variety such that~$\hat X$ is smooth and
a one-dimensional torus $\GG \subseteq \bar \TT$
has $\bar x_0  \in \bar X$ as an attractive fixed
point and acts freely on $\hat X$.
Taking $\{0\} \ne \tau \preccurlyeq \omega$ and
its face variety $\bar X_\tau \subseteq \bar X$,
we obtain a \emph{projective face variety}
$X_\tau \subseteq X$ fitting into the commutative diagram
\[
\xymatrix{
{\hat X_\tau}
\ar@{}[r]|{\subseteq}
\ar[d]_{/\GG}^{p_\tau}
&
{\hat X}
\ar[d]^{/\GG}_{p}
\\
X_\tau
\ar@{}[r]|{\subseteq}
&
X,
}
\]
where the inclusions are closed embeddings, the varieties
$X_\tau$ and $X$ are smooth, projective.
We set $X_{\{0\}} :=  \emptyset$.
Observe
\[
X_\tau \ = \ p(\hat X_\tau),
\qquad
X_{\omega} \ = \ X.
\]
The maps $p$, $p_\tau$ are $\GG$-principal bundles.
The actions of $\bar \TT$ on $\hat X$ and $\bar \TT_\tau$ on $\hat X_\tau$
descend to effective actions of $\TT := \bar \TT/\GG$ on $X$ and
$\TT_\tau := \bar \TT_\tau/\GG$ on $X_\tau$.
Note
\[
\dim(X) = \dim(\bar X) - 1, \quad \dim(\TT) = \dim(\bar \TT) - 1,
\]
\[
\dim(X_\tau) = \dim(\bar X_\tau) - 1,
\quad
\dim(\TT_\tau) = \dim(\bar \TT_\tau) - 1.
\]
If $\dim(\bar X_\tau)=1$, then $X_\tau$ is a point.
Now, let $\dim(\bar X_\tau) \ge 2$.
Then the pullback homomorphism of line bundles yields an
identification of divisor class groups
\[
\Cl(X_\tau)  
\ = \
\Pic(X_\tau)
\ = \
\Pic(X)
\ = \
\Cl(X)
\ =  \
\ZZ.
\]
Moreover, with the associated $M$-graded algebra $A$,
the $M_\tau$-graded face algebra~$A_\tau$ and the ideal
$I_\tau \subseteq A$ from Construction~\ref{constr:face2ideal},
the Cox rings of $X$ and $X_\tau$ are
\[
A
\ = \
\mathcal{R}(X),
\qquad\qquad
A_\tau
\ = \
\mathcal{R}(X)_\tau
\ = \ 
\mathcal{R}(X_\tau)
\ = \
\mathcal{R}(X) / I_\tau
\ = \
A / I_\tau
\]
Finally, the two quotient maps $p \colon \hat X \to X$ and
$p_\tau \colon \hat X_\tau \to X_\tau$ are the characteristic
spaces over~$X$ and $X_\tau$, respectively. 
\end{construction}

\begin{proof}
Constructions~\ref{constr:facealg},~\ref{constr:face2ideal}
and Propositions~\ref{prop:facalgfact}, \ref{prop:facealgpointedsmooth}
show that the affine face variety $\bar X_\tau$ inherits the
geometric properties of the assumption from $\bar X$.
Thus, the identification of divisor class groups, the description
of Cox rings, the statement about characteristic spaces and smoothness
of the projective face varieties $X$, $X_\tau$ follow
from~\cite[Cor.~1.6.2.6 and~1.6.4.4]{ADHL}.
\end{proof}

\begin{remark}
\label{rem:projfaceprojspace}
In the setting of Construction~\ref{constr:Xtau2},
let $\tau$ be a non zero face of the weight cone~$\omega$.
Then the following are equivalent:
\begin{enumerate}
\item
The affine face variety $\bar X_\tau$ is smooth.
\item
The projective face variety $X_\tau$ is a projective space.
\end{enumerate}
This is obvious if $\bar X_\tau$ is a curve.
Let $\dim \bar X_\tau \ge 2$.
If~(i) holds, then Proposition~\ref{prop:smoothchar} says
$\bar X_\tau = \CC^n$, where $\GG$ acts diagonally and,
as we may assume, via positive weights.
Being a smooth weighted projective space, $X_\tau$
is $\PP^{n-1}$.
If~(ii) holds, then the total coordinate space
$\bar X_\tau$ is an affine space, hence smooth.
\end{remark}

\begin{remark}
In the setting of Construction~\ref{constr:Xtau2}, let
$\tau, \sigma \preccurlyeq \omega$ be two faces of
the weight cone.
Due to the definition of the ideals $I_\tau$, $I_\sigma$
given in Construction~\ref{constr:face2ideal} and local
triviality of the $\GG$-torsor $p \colon \hat X \to X$,
we have schematic intersections
\[
\bar X_{\tau \cap \sigma}
\ = \
V(I_{\tau \cap \sigma})
\ = \
V(I_{\tau} + I_{\sigma})
\ = \
\bar X_\tau \cap \bar X_\sigma,
\qquad
X_{\tau \cap \sigma}
\ = \
X_\tau \cap X_\sigma.
\]
\end{remark}


\section{Proof of the first main theorem}

\begin{proposition}
\label{prop:smallrk2free}
Consider an effective pointed $\ZZ^k$-grading on
$A := \CC[T_1,\ldots,T_n]$ given by $\deg(T_i)=w_i\in \ZZ^k$
and a finitely generated reflexive $\ZZ^k$-graded $A$-module~$E$.
If the associated sheaf of modules $\mathcal{E}$ on $\CC^n$
is locally free outside the origin and we have $\rk_A(E) \le k-2$,
then $E$ is free.
\end{proposition}

\begin{proof}
As a reflexive module over an integral domain, $E$ is torsion free.
So, we may assume $\rk_A(E) \ge 1$ and thus, by assumption, $k \ge 3$.
Let $v \in \Hom(\ZZ^k,\ZZ)$ be a linear form with $d_i := v(w_i) > 0$
for $i=1,\ldots,n$ and consider the effective pointed $M'$-graded
algebra $A'$ given by
\[
M'
:=
\lin_\ZZ \left( \frac{1}{d_1} w_1, \ldots, \frac{1}{d_n} w_n \right)
\subseteq
\QQ^k,
\quad
A' := \CC[S_1, \ldots, S_n],
\
\deg(S_i) :=  \frac{1}{d_i}w_i.
\]
Note that $v$ extends to $\QQ^k$ and restricts to a linear form
$M' \to \ZZ$. The associated coarsening of the $M'$-grading
is the standard $\ZZ$-grading of the polynomial algebra~$A'$.
We obtain a finite free extension of the graded algebras
by 
\[
\CC[T_1,\ldots,T_n] = A \ \to \ A' := \CC[S_1, \ldots, S_n],
\qquad
T_i \ \mapsto \ S_i^{d_i}.
\]
The $A'$-module $E' := A' \otimes_A E$ is naturally $M'$-graded.
As $A'$ is flat over $A$, passing to the dual commutes
with extension of scalars. Hence, $E'$ is reflexive.
For the rank, we have
\[
r \ := \ \rk_{A'}(E')  \ = \ \rk_{A}(E) \ \le \ k-2.
\]
Moreover, the associated sheaf $\mathcal{E}'$
on $\CC^n$ is locally free outside the origin.
By suitably renumbering, we ensure that
$w_1,\ldots, w_k$ are linearly independent.
Denote by $\mathcal{E}'_{\mathrm{proj}}$
the associated coherent sheaf on $\PP^{n-1}$.  
Consider the corresponding coordinate subspace
and the restricted sheaf
\[
\LL \ := \ V(S_{k+1},\ldots,S_{n})  \ \subseteq \ \PP^{n-1},
\qquad  
\mathcal{F}' \ := \ \mathcal{E}'_{\mathrm{proj}}\vert_\LL.
\]

The torus $\TT' = \Spec \, \CC[M']$ is of dimension $k$
and the $M'$-grading of $E'$ induces a $\TT'$-linearization
of $\mathcal{E}'_{\mathrm{proj}}$,
hence of its restriction $\mathcal{F}'$ to the invariant
subspace $\LL$.
Let  $G' \subseteq \TT'$ be the kernel of ineffectivity
of the $\TT'$-action on $\LL$.
The induced action of $\TT^{k-1} \cong \TT'/G'$
on $\LL \cong \PP^{k-1}$ is effective.
Since every element \(t\in \TT'/G'\) admits a lift to
\(\TT'\), we have \(t^*\mathcal F'\cong\mathcal F'\)
and can regard~$\mathcal{F}'$ as a $\TT^{k-1}$-equivariant
vector bundle of rank at most $k-2$ on $\PP^{k-1}$
in the sense of Kaneyama~\cite[Def.~1.1]{Ka}.

By Kaneyama's splitting result~\cite[Cor.~3.5]{Ka},
the sheaf $\mathcal{F}'$ splits into line 
bundles.
As $k \geq 3$, Horrocks' restriction criterion~\cite[Cor.~2.2]{Ba}
yields that also the vector bundle
$\mathcal{E}'_{\mathrm{proj}}$ on $\PP^{n-1}$ does so:
\[
\mathcal{E}'_{\mathrm{proj}}
\ \cong \ 
\bigoplus_{j=1}^r \mathcal{O}_{\PP^{n-1}}(a_j).
\]

We now work with the coarsened $\ZZ$-grading given
by the linear form $v \colon M' \to \ZZ$. 
First we claim that we have a canonical isomorphism
of graded $A'$-modules
\[
\eta_{E'}\colon E'
\ \to \ 
\bigoplus_{m\in\ZZ}
\Gamma(\PP^{n-1},\mathcal E'_{\mathrm{proj}}(m))
\ =: \
\Gamma_*(\mathcal E'_{\mathrm{proj}}).
\]
To see this, we choose a finite graded free presentation of
the graded dual of $E'$, dualize it and use reflexivity:
\[
F_1 \longrightarrow F_0 \longrightarrow (E')^\vee
\longrightarrow 0,
\qquad\qquad
0 \longrightarrow E' \longrightarrow F_0^\vee
\longrightarrow F_1^\vee.
\]
The functor $G \mapsto \Gamma_*(\mathcal{G}_{\mathrm{proj}})$
from the category of $\ZZ$-graded $A'$-modules
to itself is left exact.
Moreover, $\eta_G$ is an isomorphism for any finitely
generated graded free module $G$, since
\[
\Gamma(\PP^{n-1},\mathcal O_{\PP^{n-1}}(m))
\ \cong  \
A'_m
\]
for all $m \in \ZZ$.
Applying $\Gamma_*$ to the second exact sequence
above and comparing kernels via $\eta_{F_0^\vee}$ and
$\eta_{F_1^\vee}$ proves the claim.

Now, using the splitting of $\mathcal E'_{\mathrm{proj}}$
from above, we see that $E'$ is free as a
$\ZZ$-graded $A'$-module:
\[
E'
\ \cong \
\Gamma_*(\mathcal E'_{\mathrm{proj}})
\ \cong \
\bigoplus_{j=1}^r \Gamma_*(\mathcal O_{\PP^{n-1}}(a_j))
\ \cong \
\bigoplus_{j=1}^r A'(a_j).
\]

Finally, we show that $E$ is free.
Denoting by $\mathfrak{m}$ and $\mathfrak{m}'$
the vanishing ideals of the origins in $\Spec(A)$
and $\Spec(A')$, respectively, we obtain
\[
E/\mathfrak{m} E
\ \cong \
E'/\mathfrak{m}'E'
\ \cong \
\CC^r.
\]
By the graded version of Nakayama's lemma,
$E$ has a homogeneous generator system of
length $r = \rk(E)$,
which yields an isomorphism $A^r \to E$.
\end{proof}

\begin{theorem}
\label{thm:main-alg}
Let $X$ be a pointed factorial effective affine $\TT$-variety,
smooth outside its apex. If
\[
    2\dim(\TT) \ > \  \dim(X)+3,
\]
then there is an isomorphism of $\TT$-varieties
$X \cong \CC^n$, where the torus $\TT$ acts diagonally
on $\CC^n$.
\end{theorem}

\begin{proof}
We proceed by induction on $k := \dim(\TT)$.
The first non-void case is $k=4$.
Then $\dim(X) = 4$ and by effectivity of the
$\TT$-action, $X$ is a pointed, factorial,
affine, toric variety and thus equivariantly
isomorphic to $\CC^4$ with the standard torus
action.

Let $k \ge 5$. 
First assume that the apex $x_0 \in X$ is singular.
Let $A$ be the $M$-graded affine algebra corresponding
to the affine $\TT$-variety $X$ and take a facet
$\tau\preceq\omega(A)$.
The face variety $Y := X_\tau$, endowed with the
action of the face torus $\TT_Y := \TT_\tau$, is effective,
pointed, factorial and smooth outside its apex; see
Propositions~\ref{prop:facalgfact}
and~\ref{prop:facealgpointedsmooth}.
Corollary~\ref{cor:facealgsmall} yields
\[
2\dim(\TT_Y)
\ = \
2k-2
\ > \
\dim(X)+1
\ \ge \
\dim(Y)+3.
\]
Thus, the induction hypothesis applies and gives 
$B := A_\tau = \CC[S_1,\ldots,S_m]$ 
with algebraically independent $M$-homogeneous
$S_i \in A$ for the face algebra.
In particular, $Y \cong \CC^m$. 
Now, coarsen the $M$-grading of $A$ to a $\ZZ$-grading
of $A$ as in Construction~\ref{constr:coarsen2Z}
and choose a minimal $\ZZ$-graded presentation 
\[
A \ = \ B[T_1,\ldots,T_r]/J
\]
in the sense that the classes $t_1,\ldots,t_r \in A$ of the
$T_i$ form a $\ZZ$-homogeneous generator system
of shortest length $r$ for the $B$-algebra $A$.
Now, $B \subseteq A$ is the $\ZZ$-degree zero part
and, by minimality, all~$t_i$ are of positive $\ZZ$-degree.
As $X$ is singular, $A$ is not a polynomial algebra,
hence the homogeneous ideal $J$ is non-trivial.
Thus, there is a smallest $b \in \ZZ_{>0}$
with $J_b \ne \{0\}$.

\emph{Claim:} The $t_i \in A$ of $\ZZ$-degree less than $b$
are algebraically independent over~$B$.
Using Proposition~\ref{prop:facealgpointedsmooth},
we find for any $y \in Y$ different from the apex
$x_0 \in X$ a function $f \in B$ with $f(x_0) = 0$
and $y \in V := Y \setminus V(f)$
such that we have a commutative diagram
\[
\xymatrix{
{\pi^{-1}(V)}
\ar[rr]^{\cong}
\ar[dr]_\pi
&&
V \times \CC^q
\ar[dl]^{\pr_V}
\\
& V & 
}
\]
where $q = \dim(X) -\dim(Y)$.
In other words, the localization $A_f$ by $f \in B \subseteq A$ 
is a polynomial algebra over $B_f$ in elements
$h_1, \ldots, h_q \in A$ of positive $\ZZ$-degree.
Choose homogeneous $H_i \in B[T_1,\ldots,T_r]$
mapping to $h_i$ with $\deg(H_i) = \deg(h_i)$.
This gives us a graded $B_f$-algebra homomorphism
\[
A_f \ \to \ B_f[T_1,\ldots,T_r],
\qquad
h_i \ \mapsto \ H_i,
\]
mapping $B_f[t_i; \ \deg(t_i) < b]$ isomorphically
onto $B_f[T_i; \ \deg(T_i) < b]$.
We conclude that the $t_i$ of $\ZZ$-degree less than $b$
are algebraically independent over $B_f$, hence also
over $B$ and our claim is verified.

Its proof also shows that for
$\mathcal{B} := \mathcal{O}_Y$, the 
$\ZZ$-graded $\mathcal{B}$-module
$\mathcal{A} := \pi_*\mathcal{O}_X$ on~$Y$,
which equals the quasicoherent sheaf defined
by the $\ZZ$-graded $B$-module~$A$, is locally
free apart from the apex.
As a consequence, the $\ZZ$-homogeneous coherent
component $\mathcal{A}_b$ of $\mathcal{A}$,
corresponding to $A_b \subseteq A$,
is locally free apart from the apex.

We show that $A_b$ is reflexive.
The $S_1,\ldots,S_m \in B$ cut out in $Y$
the apex $x_0$ and in~$X$ the fiber $\pi^{-1}(x_0)$,
which, due to Proposition~\ref{prop:facealgsmall},
is of codimension at least two in~$X$.
Normality of $A$ yields
\[
A \ = \ \bigcap_{i=1}^m A_{S_i},
\qquad
A_b \ = \ \bigcap_{i=1}^m (A_b)_{S_i}.
\]
As observed before, $\mathcal{A}_b$ is locally free
on each $Y_{S_i}$, hence it is reflexive there.
As taking duals commutes with localization,
we see that $A_b$ is reflexive:
\[
A_b
\ \subseteq \
A_b^{**}
\ \subseteq \
\bigcap_{i=1}^m(A_b^{**})_{S_i}
\ = \
\bigcap_{i=1}^m(A_b)_{S_i}
\ = \ A_b.
\]

Now consider the $\ZZ$-graded vanishing ideal
$I_Y \subseteq A$ of $Y \subseteq X$, which
is generated by all homogeneous elements of
positive $\ZZ$-degree; see
Construction~\ref{constr:face2ideal}.
It gives us a $\ZZ$-graded $B$-module
\[
F_b \ := \ (I_Y^2)_b \ \subseteq \ (I_Y)_b \ = \ A_b,
\]
generated by the products of $t_{i}$, the 
$\ZZ$-degrees of which sum up to $b$.
By the claim verified before, these products
even form a $B$-basis of $F_b$, meaning that
$F_b$ is free and thus the associated
$\mathcal{B}$-module $\mathcal{F}_b$ on $Y$
is locally free. Set
\[
E_b
\ := \ 
A_b/F_b
\ = \
(I_Y)_b / (I_Y^2)_b
\ = \
(I_Y / I_Y^2)_b. 
\]
Over $Y \setminus \{x_0\}$, the associated coherent
sheaf $\mathcal{E}_b$ is the degree-$b$ summand of the
conormal bundle of $Y$, hence locally free;
see Proposition~\ref{prop:facealgpointedsmooth}.
Since $F_b$ is free, $\mathcal{E}_b$ is locally free
apart from  the apex and
\[
m
\ = \
\dim(Y)
\ \ge \
\dim(\TT_Y)
\ = \
k-1
\ \ge \
3,
\]
we can apply~\cite[Lemma~2.3]{NoRa}, showing that the $B$-module
$E_b$ is reflexive.
Using the assumption of the theorem,
$k = \dim(\TT) = \dim(\TT_Y)+1$
and effectivity of the actions of these tori, we can estimate
\[
\rk_B(E_b)
\le
\rk_B(I_Y/I_Y^2) 
=
\dim(X)-\dim(Y)
<
2\dim(\TT) - 3 - \dim(\TT_Y)
=
k-2.
\]

Remember that $B = \CC[S_1,\ldots,S_m]$ is effectively
graded by the face lattice $M_\tau \cong \ZZ^{k-1}$,
contained in the grading lattice $M$ of $A$.
Decompose $E_b$ into $B$-submodules according to the cosets
of $M_\tau$ in $M$.
Translating the degrees of each nonzero summand by the negative
of a representative of its coset gives $E_b$ an $M_\tau$-grading
compatible with that of $B$.
Since $\rk_B(E_b) \le k-3$ and $\rk(M_\tau)=k-1$,
Proposition~\ref{prop:smallrk2free} shows that $E_b$
is free.

Write $d_i:=\deg_{\ZZ}(t_i)$ for the members
$t_1, \ldots, t_r \in A$ of our minimal $\ZZ$-homogeneous
generator system and let $S$ be the set of all
$i$ with $d_i=b$.
Then any element $c \in J_b$ is represented by a polynomial
of the form
\[
g_c
\ := \   
p(T_j; \ d_j < b) + \sum_{i \in S}a_iT_i,
\qquad
p \in B[T_j; \ d_j < b], \ a_i \in B,
\]
where each monomial of $p$ has at least two variable factors.
Take a non-zero $c \in J_b$.
Then $c$ has trivial class in $A_b$.
By algebraic independence of the $t_j$ with $d_j < b$,
at least one $a_i$ in the presentation $g_c$
must be non-zero.
Reducing modulo $I_Y^2$ gives a non-trivial relation
among the classes of the $t_i$, $i \in S$, which
generate $E_b$. Thus,
\[
\rk_B(E_b) \ < \ |S|.
\]  
Replace these $t_i$, $i \in S$, by the lifts in $A_b$ of
the members of a $B$-basis of $E_b$.
Together with the remaining generators they still
generate $A$ over $B$.
So, we found a shorter generator system than $t_1,\ldots,t_r$,
which contradicts the minimality of $r$.
Hence the apex is smooth, and Proposition~\ref{prop:smoothchar}
gives the assertion.
\end{proof}

\begin{proof}[Proof of Theorem~\ref{mainthm}]
Note that, being smooth, complete and of Picard number
one, $X$ is even projective~\cite[Rem.~3.4 and~5.3]{Fu}.
If $X$ admits no torus action, then there is nothing to
show.
So, we may assume that $X$ admits a non-trivial
$\CC^*$-action.
Then, for any non-fixed point $x \in X$, the closure
of its orbit is a rational curve in~$X$, showing that
$X$ is uniruled.

As on any uniruled variety, the canonical divisor $K_X$
of $X$ is not nef~\cite[Ex.~9.14]{De}.
Since $X$ is of Picard number one, we obtain that its
closed cone of curves is just a single $K_X$-negative
extremal ray, which contracts to a point.
Applying the contraction theorem~\cite[Cor.~8.4(b)]{De}
to an integral curve $C \subseteq X$ gives the exact
sequence
\[
\xymatrix{
0
\ar[r]
&
\Pic(\mathrm{pt})
\ar[rr]
&&
\Pic(X)
\ar[rr]^{L \mapsto L \cdot C}
&&
{\ZZ}.
}
\]
Consequently, the Picard group of $X$ is free abelian of
rank one.
By smoothness, $\Pic(X)$ coincides with the divisor class
group $\Cl(X)$. Let $D$ be an ample divisor, the class 
of which generates $\Cl(X) \cong \ZZ$.
Then the Cox ring of $X$ is given as $\ZZ$-graded ring
by
\[
R
\ := \   
\mathcal{R}(X)
\ \cong \
\bigoplus_{m \in \ZZ} \Gamma(X,\mathcal{O}_{mD}).
\]

Ampleness of the divisor $D$ ensures finite generation of 
the Cox ring and, according to~\cite[Thm.~1.3.3.3]{ADHL},
it is a factorial ring.
The total coordinate space $\bar X = \Spec \, R$
comes with a pointed $\CC^*$-action, given by the
$\ZZ$-grading.
Removing the apex from~$\bar X$ gives the characteristic
space $\hat X$, and we have a good quotient $\hat X \to X$
for the $\CC^*$-action.
Using for instance~\cite[Cor.~1.6.2.6]{ADHL}, we see
that $\hat X$ is smooth.

Now, let $\TT_X \subseteq \Aut(X)$ be a maximal torus.
Then the action of $\TT_X$ on~$X$ lifts to an action 
on $\hat X$, commuting with the $\CC^*$-action already given
there and turning the quotient map $\hat X \to X$ into a
$\TT_X$-equivariant morphism; see~e.g.~\cite[Thm.~4.2.3.2]{ADHL}.
In particular, this gives us an effective action of
$\TT := \TT_X \times \CC^*$ on~$\hat X$.
By normality, this action extends to $\bar X$.

Altogether, $\bar X$ is a pointed, factorial, effective
affine $\TT$-variety, smooth outside its apex.
Thus, we are in the setting of Theorem~\ref{thm:main-alg}.
Now, $\bar X$ can't be a $\CC^n$ with diagonal
$\TT$-action, because otherwise $X = \hat X / \CC^*$
would be a smooth weighted projective space,
that means a projective space, which is excluded
by the assumptions of Theorem~\ref{mainthm}.
So the estimate in Theorem~\ref{thm:main-alg}
can't hold and we arrive at

\[
\dim(\TT_X)
\ = \
\dim(\TT)-1
\ \le \
\frac{\dim(\bar X)+3}{2} - 1
\ = \
\frac{\dim(X)}{2} + 1.
\]
\end{proof}


\section{Proof of the second main theorem}
\label{sec:proof-main-thm-2}

Our proof of Theorem~\ref{mainthm2} relies on
a detailed study of the geometry around facet varieties
in the equality case of Theorem~\ref{mainthm}.
The preparing steps are the subsequent
Propositions~\ref{gh-eq:facets} to~\ref{gh-eq:classification},
building on each other.

\begin{proposition}
\label{gh-eq:facets}
In the setting of Construction~\ref{constr:Xtau2},
let $2\dim(\TT)=\dim(X)+2$
and assume that $X$ is not a projective space.
\begin{enumerate}
\item
Any extremal ray of the weight cone $\omega$ is contained in a facet
$\tau \preccurlyeq \omega$ such that $X_\tau$ is a projective space.
\item
For any facet $\sigma\preccurlyeq\omega$ with $X_\sigma$ not a
projective space, $X_\sigma$ is of codimension two in $X$ and
itself attains equality in the rank bound:
\[
2\dim(\TT_\sigma) \ = \ \dim(X_\sigma)+2 \ = \ \dim(X).
\]
\end{enumerate}
\end{proposition}

\begin{proof}
We begin by showing~(ii).
Let $\sigma \preccurlyeq \omega$ be a facet such that $X_\sigma$ is
not a projective space.
Since $X$ is not a projective space, $\bar X$ is singular at its
apex; see Remark~\ref{rem:projfaceprojspace}.
Thus, Corollary~\ref{cor:facealgsmall} and
Construction~\ref{constr:Xtau2} give
\[
\dim(X_\sigma)
\ = \
\dim(\bar X_\sigma)-1
\ \leq \
\dim(\bar X)-3
\ = \
\dim(X)-2.
\]
From Construction~\ref{constr:Xtau2} we also infer that
$X_\sigma$ is smooth, projective, and, as $X_\sigma$ is not a
point, it is of Picard number one with divisor class group
$\Cl(X_\sigma) \cong \ZZ$ and Cox ring
$\mathcal{R}(X_\sigma) = A_\sigma$.
The torus $\TT_\sigma$ acts effectively on $X_\sigma$ and
its dimension equals $\dim(\TT)-1$.
Thus, Theorem~\ref{mainthm} and the above estimate
yield the assertion:
\[
\dim(X)
\ = \
2\dim(\TT_\sigma)
\ \le \
\dim(X_\sigma)+2
\ \le \
\dim(X).
\]

We turn to (i). Let $\varrho \preccurlyeq \omega$ be an extremal
ray and $\sigma_1, \ldots, \sigma_r$ the facets of $\omega$ containing
$\varrho$.
For each $\sigma_i$ take a linear form $v_i\colon M \to \ZZ$
as in Construction~\ref{constr:coarsen2Z}.
As the $v_i$ span $\varrho^\perp$ over $\QQ$ and $\bar \TT$
acts effectively on $\bar X$, we have
\[
r
\ \ge \
\dim(\omega)-1
\ = \
\dim(\bar \TT)-1
\ = \
\dim(\TT).
\]
Let $\hat x_\varrho \in \hat X_\varrho$ and denote by $\mathfrak{m}$
its vanishing ideal in $A = \mathcal{R}(X)$.
For every face
$\varrho \preccurlyeq \tau \preccurlyeq \omega$
consider the vector subspace
\[
L_\tau
\ := \
(I_\tau+\mathfrak m^2)/\mathfrak m^2
\ \subseteq \
V \ := \
\mathfrak m/\mathfrak m^2.
\]
Then $V/L_\tau$ is the cotangent space of $\bar X_\tau$ at
$\hat x_\varrho$.
Proposition~\ref{prop:facealgpointedsmooth} tells us that
$\bar X_\tau$ is smooth at $\hat x_\varrho$.
Hence, the dimension of $L_\tau$ is given by the difference
\[
\dim(L_\tau)
\ = \
\dim(\bar X) - \dim(\bar X_\tau).
\]

Suppose, for a contradiction, that none of the $X_{\sigma_i}$
is a projective space.
Then, according to Construction~\ref{constr:Xtau2} and~(ii),
for every $i$, we obtain
\[
\dim(L_{\sigma_i})
\ = \
\dim(X)-\dim(X_{\sigma_i})
\ = \
2.
\]
Moreover, for every $i$, the algebra $A_{\sigma_i}$ is pointed
and factorial by Proposition~\ref{prop:facalgfact},
and $\bar X_{\sigma_i}$ is singular at the apex and smooth
elsewhere by Remark~\ref{rem:projfaceprojspace} and
Proposition~\ref{prop:facealgpointedsmooth}.
For $j \ne i$, the face $\sigma_i\cap\sigma_j$ of $\sigma_i$
is proper, and applying Corollary~\ref{cor:facealgsmall}
to $\bar X_{\sigma_i}$ gives
\[
\dim(\bar X_{\sigma_i\cap\sigma_j})
\ \le \
\dim(\bar X_{\sigma_i})-2
\ = \
\dim(\bar X)-4.
\]
Recall $I_{\sigma_i}+I_{\sigma_j}=I_{\sigma_i\cap\sigma_j}$ from
Remark~\ref{rem:intersectfacevar}.
Then, according to the definition of $L_{\sigma_i}, L_{\sigma_j}$,
we obtain
\[
\dim(L_{\sigma_i}+L_{\sigma_j})
\ = \ 
\dim(L_{\sigma_i\cap\sigma_j})
\ = \ 
\dim(\bar X)-\dim(\bar X_{\sigma_i\cap\sigma_j})
\ \ge \ 
4.
\]
Consequently,
\[
L_{\sigma_i}\cap L_{\sigma_j}
\ = \ 
\{0\}.
\]

We show that the sum of all the $L_{\sigma_i}$ is direct.
Coarsening the $M$-grading of~$A$ by $v=(v_1,\ldots,v_r)$
gives a nonnegative $\ZZ^r$-grading.
Then $I_{\sigma_i}$ is the sum of all homogeneous components
with positive $i$-th degree; use Construction~\ref{constr:face2ideal}.
As $\hat x_\varrho$ lies in each $\bar X_{\sigma_i}$,
all homogeneous elements of nonzero multidegree vanish at
$\hat x_\varrho$.
Thus $\mathfrak{m}$ is $\ZZ^r$-homogeneous and,
with the induced grading of $V$, we obtain
\[
V
\ = \
\bigoplus_{w\in\ZZ_{\geq 0}^r} V_w,
\qquad\qquad
L_{\sigma_i}
\ = \
\bigoplus_{w_i>0}V_w.
\]
Since the $L_{\sigma_i}$ intersect pairwise trivially, no nonzero
$V_w$ occurs in two of these sums. This leads to a contradiction
to our assumption:
\[
2\dim(\TT)
\ \leq \
2r
\ = \
\dim\biggl(\bigoplus_{i=1}^r L_{\sigma_i}\biggr)
\ \le \
\dim(V)
\ = \
\dim(\bar X)
\ = \ \dim(X)+1.
\]
\end{proof}

\begin{proposition}
\label{gh-eq:normal}
In the setting of Proposition~\ref{gh-eq:facets}, write
$\dim(X)=2s$ and let $\sigma \preccurlyeq \omega$ be a
facet such that $Y := X_\sigma$ is a projective space.
Take the primitive linear form $v \colon M \to \ZZ$
defining $\sigma$ as in Construction~\ref{constr:coarsen2Z}.
Then $s \geq 2$ and we have
\[
Y \ \cong \ \PP^s,
\qquad\qquad
\dim(\TT_\sigma)
\ = \
\rk(N_{Y/X})
\ = \
s.
\]
The $\CC^*$-action on $X$ induced by $v$ fixes $Y$ pointwise and
each $t \in \CC^*$ acts on the fibers of $N_{Y/X}$ via multiplication
by $t$.
Moreover, $N_{Y/X}$ does not split into a direct sum of line bundles.
\end{proposition}

\begin{proof}
Set $\bar Y := \bar X_\sigma$ and $\hat Y := \hat X_\sigma$.
Adopting the notation from the proof of Theorem~\ref{thm:main-alg},
we write $k := \dim(\bar \TT)$ and $m: = \dim(\bar Y)$.
Then
\[
k \ = \ s+2,
\qquad\qquad
\dim(\bar X) \ = \ 2k-3.
\]
By Remark~\ref{rem:projfaceprojspace}, $\bar X$ is singular at
its apex whereas $\bar Y$ is smooth.
Thus, effectivity of the $\bar \TT_\sigma$-action on $\bar Y$
and Corollary~\ref{cor:facealgsmall} imply
\[
k-1
\ = \
\dim(\bar{\TT}_\sigma)
\ \le \
m
\ \le \
\dim(\bar X)-2
\ = \
2k-5.
\]
In particular, $k\geq4$ and $m\geq3$.
By Construction~\ref{constr:Xtau2} and Proposition~\ref{prop:smoothchar},
there are algebraically independent $M_\sigma$-homogeneous
$S_i \in A_\sigma$ such that
\[
B
\ := \
A_\sigma
\ = \
\mathcal{R}(Y)
\ = \
\CC[S_1,\ldots,S_m]
\]
We now follow the proof of Theorem~\ref{thm:main-alg}.
Coarsen the $M$-grading of $A=\mathcal R(X)$ via~$v$.
Then $A_0=B$ and we choose a presentation
\[
A
\ = \
B[T_1,\ldots,T_r]/J,
\qquad\qquad
d_i \ := \ \deg_{\ZZ}(T_i) \ > \ 0,
\]
such that the classes $t_1,\ldots,t_r$ of the $T_i$ form a
$\ZZ$-homogeneous generator system of shortest length for
the $B$-algebra $A$.
As $\bar X$ is singular, $J$ is nontrivial.
Let $b \in \ZZ$ minimal with $J_b\ne\{0\}$.
Consider the $B$-modules
\[
F_b \ := \ (I_\sigma^2)_b \ \subseteq \ A_b,
\qquad\qquad
E_b \ := \ A_b/F_b \ = \ (I_\sigma/I_\sigma^2)_b.
\]
As in the proof of Theorem~\ref{thm:main-alg}, we see that
the $t_i$ of degree less than $b$ are algebraically independent
over $B$ and thus $F_b$ is free.
Moreover, $A_b$ is reflexive by normality of $A$ and
Propositions~\ref{prop:facealgpointedsmooth}
and~\ref{prop:facealgsmall}.
Since $E_b$ is locally free outside the
apex of $\bar Y$ and $m \ge 3$,
we obtain reflexivity of $E_b$ by
applying \cite[Lemma~2.3]{NoRa} to
\[
0
\longrightarrow
F_b
\longrightarrow
A_b
\longrightarrow
E_b
\longrightarrow
0.
\]

We claim that $E_b$ is not free. Set $S := \{i; \ d_i=b\}$.
As at the end of the proof of Theorem~\ref{thm:main-alg},
any nonzero element of $J_b$ gives a nontrivial $B$-linear
relation among the classes of the $t_i$, $i\in S$, in $E_b$.
Thus $\rk_B(E_b)<|S|$.
If $E_b$ were free, we could replace the $t_i$, $i \in S$,
by lifts in $A_b$ of the members of a $B$-basis of $E_b$.
As $F_b$ is generated by products of the $t_j$ with $d_j<b$,
this would give a shorter generator system, a contradiction.

Shifting degrees according to the cosets of $M_\sigma$ in $M$
as in the proof of Theorem~\ref{thm:main-alg} gives $E_b$
an $M_\sigma$-grading compatible with that of $B$.
As $\rk(M_\sigma)=k-1$, Proposition~\ref{prop:smallrk2free}
would give freeness of $E_b$ for
$\rk_B(E_b) \le k-3$. 
We conclude
\[
k-2
\ \le \
\rk_B(E_b)
\ \le \
\rk_B(I_\sigma/I_\sigma^2)
\ = \
2k-3-m
\ \le \
k-2.
\]
Consequently, $m=k-1=s+1$ and $\dim(Y)=s$. Moreover, over $\hat Y$
the sheaf associated with $E_b$ is the degree-$b$ summand of the conormal
bundle of $\hat Y$ in $\hat X$. Having full rank, this summand
coincides with the whole bundle.

By Construction~\ref{constr:face2ideal} the $\CC^*$-action fixes
$\bar Y$ pointwise.
The differentials of the $f \in A_b$ span the conormal spaces along
$\hat Y$. Thus $f(t \cdot x)=t^b f(x)$ shows that $t$ acts on the
fibers of $N_{\hat Y/\hat X}$ by multiplication by $t^b$.
By Proposition~\ref{prop:facealgpointedsmooth} every $b$-th root
of unity therefore fixes a nonempty open subset of $\bar X$ pointwise.
As $v$ is primitive and $\bar \TT$ acts effectively, we obtain $b=1$.

The canonical morphism $\hat Y \to Y \times_X\hat X$ is an
isomorphism, being a morphism of $\GG$-torsors over $Y$,
see Construction~\ref{constr:Xtau2}.
Thus, by flat base change, we obtain a $\CC^*$-equivariant
identification $N_{\hat Y/\hat X} \cong p_\sigma^*N_{Y/X}$.
This proves the assertion on the action.
Finally, if $N_{Y/X}$ split into line bundles, its pullback to
the characteristic space $\hat Y$ would be trivial;
use~\cite[Lemma~1.3.3.2]{ADHL}.
Using reflexivity of $E_1$ and $m \ge 3$, we arrive at 
a contradiction:
\[
A_1
\ = \
E_1
\ \cong \
\Gamma(\hat Y,p_\sigma^*N_{Y/X}^{\vee})
\ \cong \
B^s.
\]
\end{proof}

\begin{proposition}
\label{gh-eq:cox}
In the setting of Proposition~\ref{gh-eq:normal},
set $\bar Y:=\bar X_\sigma$ and $\hat Y:=\hat X_\sigma$.
Let $\bar\pi \colon \bar X \to \bar Y$ be the good quotient
of Construction~\ref{constr:facealg},
set $\hat U:=\bar\pi^{-1}(\hat Y)$ and $U:=p(\hat U)$
and write $N:=N_{Y/X}$ for the normal bundle.
Then the following hold.
\begin{enumerate}
\item
We have a canonical $\bar \TT$-equivariant isomorphism
$\hat U \cong \hat Y\times_Y N$ over $\hat Y$ and
a canonical $\TT$-equivariant one $U\cong N$ over $Y$.
They identify $\hat Y$ and $Y$ with the respective
zero sections.
\item
Let $\lambda_v \colon \CC^* \to \bar \TT$ be the one-parameter
subgroup defined by $v$ as in~\ref{gh-eq:normal} and set
$\hat Z := \hat U \setminus \hat Y$.
Then under the first isomorphism from~(i), the map
\[
q \colon \hat Z \ \to \ Z,
\qquad
(\hat y,\xi) \ \to \ [\xi]
\]
is a characteristic space with characteristic torus
$\HH:=\GG \times \lambda_v(\CC^*) \subseteq \bar \TT$.
Moreover, $\bar X$ is a total coordinate space for $Z$.
\item
Let $\varphi\colon Z:=\PP_Y(N)\to Y$ be the bundle of lines in $N$.
With respect to the basis of $\Cl(Z)$ given by
$\varphi^*\mathcal O_Y(1)$ and $\mathcal O_Z(1)$, we have
\[
\qquad\qquad
\mathcal{R}(Z)
\ = \
A
\ = \
\mathcal{R}(X),
\qquad
\deg_{\mathcal R(Z)}(f_u)
\ = \
\bigl(\deg_{\mathcal R(X)}(f_u),v(u)\bigr)
\]
for every nonzero $M$-homogeneous $f_u\in A_u$. In particular, the
Cox grading of $X$ is obtained by projecting onto the first coordinate.
\end{enumerate}
\end{proposition}

\begin{proof}
Consider the restricted quotient map $\hat \pi \colon \hat U \to \hat Y$.
The one-parameter subgroup defined by $v$ fixes $\hat Y$ pointwise
and induces a nonnegative $\ZZ$-grading on $\hat \pi_*\mathcal{O}_{\hat U}$.
The resulting $\mathcal O_{\hat Y}$-algebra and its ideal of positive
degrees are
\[
\mathcal{A}
\ := \
\hat \pi_*\mathcal O_{\hat U}
\ = \
\bigoplus_{j \ge 0}\mathcal{A}_j,
\qquad\qquad
\mathcal I
\ := \
\bigoplus_{j>0}\mathcal{A}_j.
\]
Construction~\ref{constr:face2ideal} yields
$\mathcal{A}_0 = \mathcal{O}_{\hat Y}$ and that
$\mathcal I$ is the ideal of the section $\hat Y \subseteq \hat U$.
As seen in the proof of Proposition~\ref{gh-eq:normal},
the $\ZZ$-grading of $\mathcal I/\mathcal I^2$ is concentrated
in degree one.
Since $(\mathcal I^2)_1=0$, we obtain canonical identifications
\[
\mathcal A_1
\ \cong \
\mathcal I/\mathcal I^2
\ \cong \
p_\sigma^*N^\vee.
\]

We claim that multiplication gives a graded isomorphism
$\Sym_{\mathcal{O}_{\hat Y}}\mathcal{A}_1 \to  \mathcal{A}$.
Indeed, for every affine open subset $V\subseteq\hat Y$,
Proposition~\ref{prop:facealgpointedsmooth} gives a $\CC^*$-equivariant
isomorphism of $\bar\pi^{-1}(V)$ onto the normal bundle of $V$ in
$\bar\pi^{-1}(V)$.
By Proposition~\ref{gh-eq:normal}, the $\CC^*$-action is the scalar
multiplication on its fibers.
Thus the grading over $V$ is the usual grading by symmetric degree.

Taking relative spectra gives the first isomorphism of~(i).
It is $\bar \TT$-equivariant, because $\bar \TT$ preserves
the grading and the multiplication.
On $N$ the action of~$\bar \TT$ factors through $\TT$.
Passing to the quotient by $\GG$ gives the second
isomorphism of~(i).

By Construction~\ref{constr:face2ideal}, $\lambda_v(\CC^*)$
fixes $\hat Y$ pointwise. Since $\GG$ acts freely on $\hat Y$,
the two subgroups intersect trivially. Under the identification of~(i),
the action of $\HH$ is given by
\[
(g,t)\cdot(\hat y,\xi)
\ = \
(g\cdot\hat y,t\xi).
\]
Denoting by $\mathcal O_Z(-1)^\times$ the tautological
line bundle with its zero section removed, we obtain
an isomorphism over $Z$:
\[
\hat Z
\ \cong \
(Z\times_Y\hat Y)\times_Z\mathcal O_Z(-1)^\times.
\]
Thus $q \colon \hat Z \to Z$ is an $\HH$-principal bundle and,
in particular, a good quotient.
As $\HH$ acts freely on $\hat Z$ with closed orbits, the action
is strongly stable in the sense of~\cite[Def.~1.6.4.1]{ADHL}.
We have
\[
\bar X \setminus \hat Z
\ = \
\bar\pi^{-1}(\bar x_0) \cup \bar Y.
\]
Proposition~\ref{gh-eq:normal} yields $\dim(\bar Y)=s+1$ and
$\bar Y$ is of codimension $s \ge 2$ in $\bar X$.
By Proposition~\ref{prop:facealgsmall}, the fiber $\bar\pi^{-1}(\bar x_0)$
is of codimension at least two as well. Hence, like $\bar X$,
$\hat Z$ is factorial with only constant invertible functions.
Now \cite[Thm.~1.6.4.3 and Cor.~1.6.4.4]{ADHL} give~(ii).

Finally, identify $\XX(\GG)$ with $\ZZ$ via the ample generator of
$\Cl(X)$.
By Construction~\ref{constr:Xtau2}, its restriction to $Y$ is the
class of $\mathcal O_Y(1)$.
Thus $p_\sigma\colon \hat Y \to Y$ is the bundle
$\mathcal O_Y(-1)^\times\to Y$.
By the above description of $q$, we obtain
\[
(q_*\mathcal O_{\hat Z})_{(d,j)}
\ \cong\
\varphi^*\mathcal O_Y(d)\otimes\mathcal O_Z(j),
\qquad (d,j) \in \ZZ^2.
\]
Restricting $u\in M$ from $\overline \TT$ to
$\HH = \GG \times \lambda_v(\CC^*)$ gives the pair
$(u|_{\GG},v(u))$.
Further restriction to $\GG$ is projection
onto the first coordinate, proving~(iii).
\end{proof}

\goodbreak

\begin{proposition}
\label{gh-eq:classification}
In the setting of Proposition~\ref{gh-eq:cox}, one of the following holds.
\begin{enumerate}
\item
$X$ is a smooth quadric $Q^{2s}$, $Y$ is a maximal linear subspace
of $X$ and $N_{Y/X}\cong\Omega_Y^1(2)$.
\item
$X$ is a Grassmannian $G(2,s+2)$, $Y$ consists of the two-dimensional subspaces
of $\CC^{s+2}$ containing a fixed line and $N_{Y/X}\cong T_Y(-1)$.
\end{enumerate}
\end{proposition}

\begin{proof}
Set $E:=N_{Y/X}^\vee$. By Proposition~\ref{gh-eq:normal}, the
torus $\TT_\sigma$ acts effectively on $Y \cong \PP^s$ and is of
dimension $s$.
Choose homogeneous coordinates $S_1,\ldots,S_{s+1}$ on $Y$ making
this action the standard one.
As $Y$ is $\TT$-invariant, $E$ is $\TT$-linearized.
Lifting $t \in \TT_\sigma$ to $\TT$ gives $t^*E\cong E$,
as in the proof of Proposition~\ref{prop:smallrk2free}.
Thus $E$ is $\TT_\sigma$-equivariant in the sense of
Kaneyama \cite[Def.~1.1]{Ka}.

We claim that $E$ is indecomposable. Otherwise, by Krull--Schmidt,
$\TT_\sigma$ permutes the finitely many isomorphism classes
of the indecomposable summands of $E$.
As $\TT_\sigma$ is divisible, this action is trivial.
Thus each summand is equivariant and hence admits a
$\TT_\sigma$-linearization, see~\cite[p.~26]{Ka}.
Being of rank less than $s$, each summand is a line bundle
by~\cite[Cor.~3.5]{Ka}.
This contradicts Proposition~\ref{gh-eq:normal}.

By \cite[Thms.~4.4 and~4.6]{Ka}, we have $E \cong F_a(\ell)$ or
$E \cong F_a^\vee(\ell)$, where
$\ell \in \ZZ$, $a=(a_1,\ldots,a_{s+1})$ and $F_a$ is
given by an exact sequence
\[
0
\longrightarrow
\mathcal{O}_Y
\xrightarrow{(S_i^{a_i})}
\bigoplus_{i=1}^{s+1}\mathcal O_Y(a_i)
\longrightarrow
F_a
\longrightarrow 0,
\qquad a_i \in \ZZ_{>0}.
\]
As $Z$ parametrizes lines in $N_{Y/X}$, we have in the grading of
Proposition~\ref{gh-eq:cox}~(iii)
\[
\mathcal R(Z)_{(d,j)}
\ = \
\Gamma\bigl(Y,(\Sym^j E)(d)\bigr),
\qquad j \ge 0.
\]
Set $B := \mathcal{R}(Y) = \CC[S_1,\ldots,S_{s+1}]$.
According to~\cite[Props.~3.1 and~3.7]{GeMa},
we obtain in the two cases, respectively,
\[
A
\ \cong \
B[T_1,\ldots,T_{s+1}] \Big/ \Big\langle\sum_{i=1}^{s+1} S_i^{a_i}T_i\Big\rangle,
\qquad\quad
A
\ \cong \
B[T_{ij}; \ 1 \le i<j \le s+1]/J,
\]
where $J$ is generated by the Pl\"ucker relations among the
variables $T_{ij}$ and the trinomials
\[
S_i^{a_i}T_{jk}-S_j^{a_j}T_{ik}+S_k^{a_k}T_{ij},
\qquad
1 \le i<j<k \le s+1.
\]
In both cases $\deg(S_i)=(1,0)$. In the first case the $T_i$ are
given by the maps $\mathcal O_Y(a_i+\ell)\to E$ in the twisted
defining sequence.
In the second case the $T_{ij}$ are given by the Koszul relations
between $S_i^{a_i}$ and $S_j^{a_j}$ in the twisted dual sequence
\[
0
\longrightarrow
E
\longrightarrow
\bigoplus_{i=1}^{s+1}\mathcal{O}_Y(\ell-a_i)
\xrightarrow{(S_i^{a_i})}\mathcal{O}_Y(\ell)
\longrightarrow
0.
\]
Consequently, the remaining degrees are respectively given by
\[
\deg(T_i) \ = \ (-a_i-\ell,1),
\qquad\qquad
\deg(T_{ij}) \ = \ (a_i+a_j-\ell,1).
\]

By Proposition~\ref{gh-eq:cox}~(iii), the first components are the
degrees in $\mathcal{R}(X)$.
Every coordinate axis lies in $\bar X$. At a nonzero point of such
an axis, the corresponding degree generates the orbit group for
$\GG$. By freeness on $\hat X$ and \cite[Prop.~1.2.2.8]{ADHL},
this group is $\ZZ$. Since the Cox grading of $X$ is positive,
all these degrees equal one. As $s\ge 2$, we obtain 
$a_1=\cdots=a_{s+1}=:b$ in either case.

We exclude $b>1$.
Otherwise, $W:=V(S_1,\ldots,S_{s+1})\subseteq\bar X$ is
$\CC^{s+1}$ or the affine cone over $G(2,s+1)$, respectively.
Thus $\dim(W) \ge s+1$, as the latter cone is of dimension $2s-1$.
At any $w \in W$ different from the apex, the defining equations
involving the $S_i$ have zero differential.
This leads to a contradiction to smoothness of $\hat X$:
\[
 \dim(T_w\bar X) \ = \ s+1+\dim(T_wW) \ \ge \  2s+2 \ > \ \dim(\bar X).
\]

Now $X=\Proj(A)$ is the smooth quadric $Q^{2s}$ in
the first case. In the second, setting $T_{0i}:=S_i$ gives precisely
the Pl\"ucker relations of $G(2,s+2)$.
By Construction~\ref{constr:face2ideal} and Proposition~\ref{gh-eq:cox}~(iii),
the ideal $I_\sigma$ is generated by the $T_i$ or the
$T_{ij}$ with $1\leq i<j\leq s+1$, respectively. Thus $Y$ is the
indicated linear space, the fixed line in~(ii) being $\CC e_0$.
Finally, the Euler sequence gives $F_a\cong T_Y$ and the above
degrees give $\ell=-2$ and $\ell=1$, respectively. Dualizing gives
the assertions on $N_{Y/X}$.
\end{proof}

\begin{proof}[Proof of Theorem~\ref{mainthm2}]
First note that the groups $\PSO(2s+2)$ and
$\PGL(s+2)$ act effectively on $Q^{2s}$ and
$G(2,s+2)$, respectively.
Both groups are of rank $s+1$ and both varieties are of
dimension $2s$, hence satisfy equality in Theorem~\ref{mainthm}.

Now, assume that equality holds in Theorem~\ref{mainthm} and let
$\TT_X \subseteq \Aut(X)$ be a maximal torus.
As seen in the proof of Theorem~\ref{mainthm}, we have
$\Cl(X) \cong \ZZ$. In particular, the action of
$\TT_X$ lifts to the characteristic space $p\colon\hat X\to X$
such that it commutes with the action of the characteristic torus
$\GG$, see \cite[Thm.~4.2.3.2]{ADHL}. 
As in the proof of Theorem~\ref{mainthm}, the resulting effective action of
$\bar \TT := \TT_X \times \GG$ extends to the total
coordinate space $\bar X := \Spec \, \mathcal{R}(X)$.
Thus we are in the setting of Construction~\ref{constr:Xtau2} and have
\[
2\dim(\TT) \ = \ 2\dim(\TT_X) \ = \ \dim(X)+2.
\]
By Proposition~\ref{gh-eq:facets}~(i), there is a facet
$\sigma \preccurlyeq \omega$ such
that $Y := X_\sigma$ is a projective space.
Propositions~\ref{gh-eq:normal} to~\ref{gh-eq:classification}
give the assertion.
\end{proof}


\medskip

\noindent
{\bf AI Disclosure.}\enspace
During the preparation of this work, the authors used
ChatGPT Pro (OpenAI) to support brainstorming, refine
arguments, and assist with preliminary literature searches.
All references, arguments, and text were independently
verified, edited, and finalized by the authors, who take
full responsibility for the content of the manuscript.

\end{document}